\documentclass[reqno,a4paper,11pt]{article}

\usepackage{amsmath,amsthm,amsfonts,amssymb}
\usepackage{enumerate,cite,graphicx,xcolor}
\usepackage[top=2cm,bottom=2cm,left=2.6cm,right=2cm]{geometry}
\usepackage[colorlinks=true,citecolor=blue!50!black,linkcolor=blue!50!black,urlcolor=blue!50!black]{hyperref}
\newtheorem{theorem}{Theorem}
\newtheorem{lemma}[theorem]{Lemma}

\newtheorem*{mainrestated}{Theorem~\ref{thm:main}}
\theoremstyle{remark}

\newcommand{\itk}[1]{\iota_t(#1,k)}
\newcommand{\ik}[1]{\iota(#1,k)}
\newcommand{\Kplus}{\mathcal{K}_k^+}

\title{\textbf{Graphs with Total $k$-Clique Isolation Number Equal to $2n/(k+2)$}\thanks{This work was supported by Beijing Natural Science Foundation (Grant No. 1252010).}}
\author{Ning Zhang,\quad Meiqin Wang,\quad Min Xu\thanks{\hangindent=1.5em Corresponding author. \newline {\em E-mail address:} xum@bnu.edu.cn (M. Xu).} }
\date{}

\begin{document}
\maketitle
\vspace{-2em}

\begin{abstract}
For a graph $G$ and an integer $k\ge3$, a set $D\subseteq V(G)$ is a total $k$-clique isolating set if $G-N[D]$ contains no copy of $K_k$ and $G[D]$ has no isolated vertices. The minimum size of such a set is denoted by $\itk{G}$. Cao, An and Wu proved that $\itk{G}\le\displaystyle\frac{2n}{k+2}$ for every connected graph $G$ of order $n$, except for the connected graphs of order $k$ or $k+1$ containing $K_k$. We characterize all extremal graphs attaining this bound.

\end{abstract}

\section{Introduction}

All graphs in this paper are finite, simple and undirected. Let $G$ be a graph with vertex set $V(G)$, edge set $E(G)$ and order $n=|V(G)|$. For a vertex $v$, let $N_G(v)$ be the set of its neighbors and let $N_G[v]=N_G(v)\cup\{v\}$. For $S\subseteq V(G)$, let $N_G[S]=\bigcup_{v\in S}N_G[v]$. We omit the subscript $G$ when there is no ambiguity. An edge $uv$ is a \emph{dominating edge} if $N[u]\cup N[v]=V(G)$. We write $G[S]$ for the subgraph induced by $S$ and $G-S$ for the graph obtained by deleting $S$. We write $G-v$ for $G-\{v\}$. The degree of $v$ is $d_G(v)=|N_G(v)|$. The minimum and maximum degrees of $G$ are denoted by $\delta(G)$ and $\Delta(G)$, respectively. We follow \cite{1} for graph-theoretical terminology and notations not defined here.

A set $D\subseteq V(G)$ is a \emph{dominating set} if $N[D]=V(G)$, that is, $G-N[D]=\varnothing$. In 2017, Caro and Hansberg \cite{CaroHansberg} studied a generalization of this concept. They called $D$ an \emph{isolating set} if $G-N[D]$ has no edges. More generally, for a family $\mathcal F$ of graphs, they defined an \emph{$\mathcal F$-isolating set} to be a set $D$ such that $G-N[D]$ contains no member of $\mathcal F$ as a subgraph.

A set $D$ is a \emph{total dominating set} if every vertex of $G$ has a neighbor in $D$. Thus $D$ is a total dominating set if and only if $D$ is a dominating set and $G[D]$ has no isolated vertices. Boyer, Goddard and Henning \cite{BGH} studied \emph{total isolating sets}, that is, isolating sets $D$ for which $G[D]$ has no isolated vertices. Cao, An and Wu \cite{CAW} defined a \emph{total $\mathcal F$-isolating set} in the same way, that is, $D$ is an $\mathcal F$-isolating set and $G[D]$ has no isolated vertices.

The case $\mathcal F=\{K_k\}$ has received particular attention \cite{BFK,CAW}. For an integer $k\ge1$, a set $D$ is a \emph{$k$-clique isolating set} if $G-N[D]$ contains no copy of $K_k$. The minimum size of such a set is the \emph{$k$-clique isolation number}, denoted by $\ik{G}$. If, in addition, $G[D]$ has no isolated vertices, then $D$ is a \emph{total $k$-clique isolating set}. The minimum size of such a set (if one exists), is the \emph{total $k$-clique isolation number}, denoted by $\itk{G}$. If $G$ contains no $K_k$, the empty set gives $\ik{G}=\itk{G}=0$.

When $k=1$, a $1$-clique isolating set is a dominating set, and a total $1$-clique isolating set is a total dominating set. Thus $\iota(G,1)$ is the domination number $\gamma(G)$, and $\iota_t(G,1)$ is the total domination number $\gamma_t(G)$ when $G$ has no isolated vertices. When $k=2$, a $2$-clique isolating set is an isolating set, and a total $2$-clique isolating set is a total isolating set. Thus $\iota(G,2)$ and $\iota_t(G,2)$ are the isolation number and the total isolation number, respectively.

Researchers have investigated the $k$-clique isolation number of a connected graph $G$ of order $n$. For $k=1$, Ore \cite{Ore} proved that $\iota(G,1)=\gamma(G)\le \displaystyle\frac{n}{2}$ if $G\ncong K_1$. Payan and Xuong \cite{PX} characterized all connected graphs attaining this upper bound. For $k=2$, Caro and Hansberg \cite{CaroHansberg} proved that $\iota(G,2)\le \displaystyle\frac{n}{3}$ if $G\notin\{K_2, C_5\}$. Boyer and Goddard \cite{BG} characterized all connected graphs with $\iota(G,2)=\displaystyle\frac{n}{3}$. For $k\ge3$, Borg, Fenech and Kaemawichanurat \cite{BFK} proved that every connected graph $G\not\cong K_k$ satisfies
\[
\ik{G}\le\frac{n}{k+1}.
\]
They also asked which connected graphs attain this bound. Chen, Cui and Zhang \cite{CCZhang} answered this question for $k=3$, and Chen, Cui and Zhong \cite{CCZ} answered it for every $k\ge4$.

We now turn to the total $k$-clique isolation number of a connected graph $G$ of order $n$. For $k=1$, Cockayne, Dawes and Hedetniemi \cite{CDH} proved that $\iota_t(G,1)=\gamma_t(G)\le \displaystyle\frac{2n}{3}$ whenever $n\ge3$. Brigham, Carrington and Vitray \cite{BCV} showed that equality holds exactly for $C_3$, $C_6$ and the graphs obtained from a connected graph by joining each vertex to one end of a disjoint copy of $K_2$. For $k=2$, Boyer, Goddard and Henning \cite{BGH} proved that $\iota_t(G,2)\le \displaystyle\frac{n}{2}$ for connected graphs of order $n\ge4$ other than $C_7$. Chen, Chen and Cui \cite{CCC} characterized all connected graphs of order $n\ge4$ with $\iota_t(G,2)=\displaystyle\frac{n}{2}$.

For $k\ge3$, let $\Kplus$ denote the family of connected graphs of order $k+1$ containing $K_k$. Cao, An and Wu proved the following sharp upper bound on the total $k$-clique isolation number of a connected graph.

\begin{theorem}[{[\citenum{CAW}]}]\label{thm:caw}
Let $k\ge3$ be an integer and let $G$ be a connected graph of order $n$. If $G\not\cong K_k$ and $G\notin\Kplus$, then
\[
\itk{G}\le\frac{2n}{k+2}.
\]
\end{theorem}

In this paper, we characterize all connected graphs attaining equality in Theorem~\ref{thm:caw}.

To describe these graphs, note that for $H\in\Kplus$ and $x\in V(H)$,
\[
d_H(x)=\delta(H)\quad\text{if and only if}\quad H-x\cong K_k.
\]

\begin{figure}[htbp]
\centering
\includegraphics[trim=2pt 2pt 2pt 2pt,width=98.78mm]{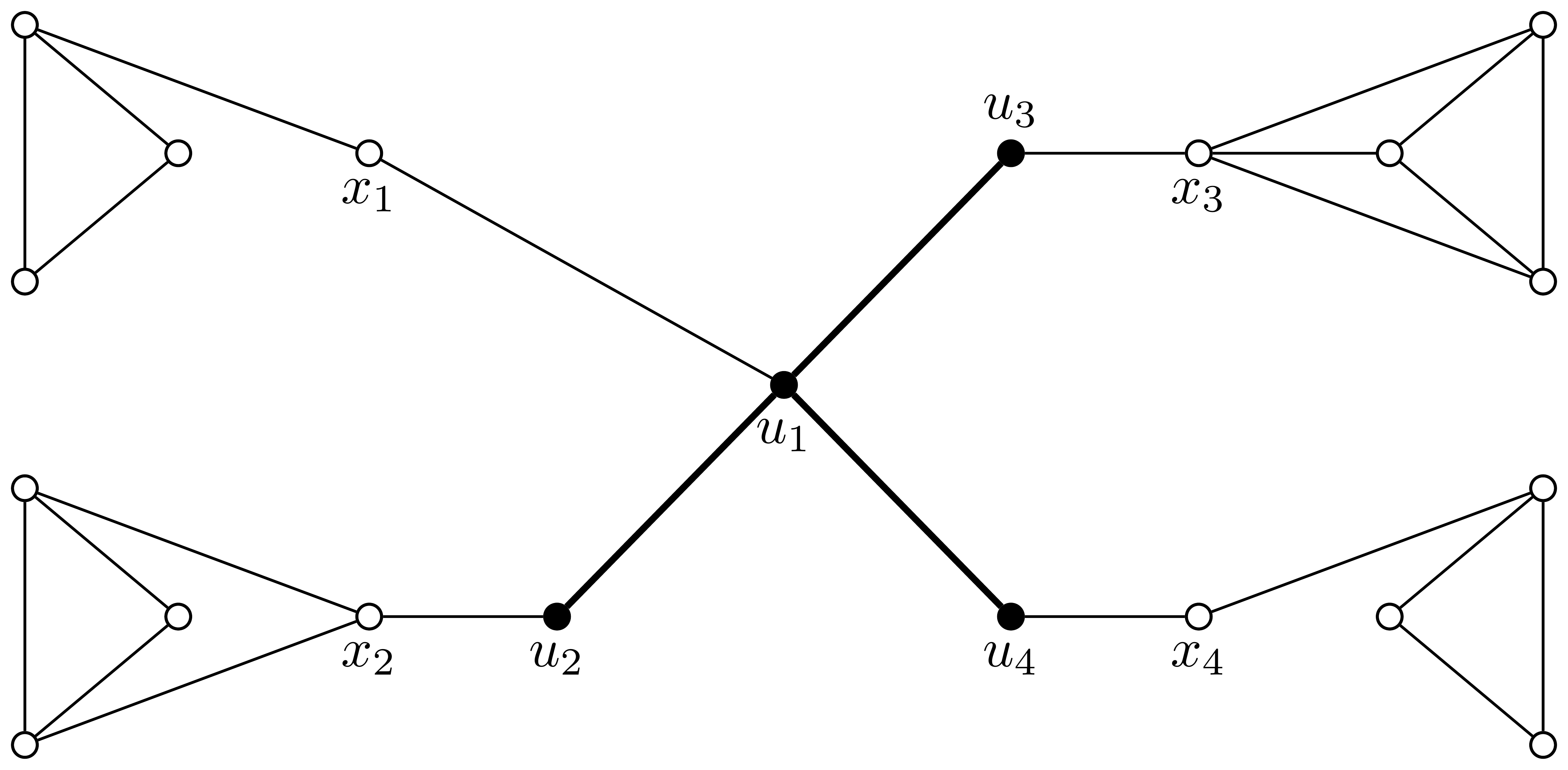}
\caption{A $\mathcal{K}_3^+$-corona of $K_{1,3}$.}
\label{fig:star}
\end{figure}

Let $G_0$ be a graph with vertex set $\{u_1,\ldots,u_q\}$. Take $H_1,\ldots,H_q\in\Kplus$ so that $G_0,H_1,\ldots,H_q$ are pairwise vertex-disjoint. In each $H_i$, choose a vertex $x_i$ of minimum degree. A \emph{$\Kplus$-corona of $G_0$} is a graph obtained from the disjoint union of $G_0,H_1,\ldots,H_q$ by adding the edges $u_ix_i$ for $1\le i\le q$. We call $G_0$ the base graph. The resulting graph has order $q(k+2)$ and is connected if and only if $G_0$ is connected. For example, let $k=3$ and let $G_0\cong K_{1,3}$. Figure~\ref{fig:star} shows an example for a $\mathcal{K}_3^+$-corona of $K_{1,3}$.

We characterize all the extremal graphs attaining the upper bound in Theorem \ref{thm:caw}.

\newcommand{\mainstatement}{%
Let $k\ge3$ and let $G$ be a connected graph of order $n\ge1$. Then
\[
\itk{G}=\frac{2n}{k+2}
\]
if and only if one of the following holds:
\begin{enumerate}[(i)]
\item $n=k+2$ and $G$ contains $K_k$;
\item $G$ is a $\Kplus$-corona of a connected graph of order at least two.
\end{enumerate}
}

\begin{samepage}
\begin{theorem}\label{thm:main}
\mainstatement
\end{theorem}
\end{samepage}

In Section~\ref{sec:prelim} we give some structural lemmas for graphs attaining equality in Theorem \ref{thm:caw}. In Section~\ref{sec:main-proof} we prove Theorem~\ref{thm:main}. In Section~\ref{sec:consequences} we conclude this paper.

\section{Structural lemmas}\label{sec:prelim}

Throughout the rest of the paper, let $k\ge3$. We call a graph \emph{exceptional} if it is isomorphic to $K_k$ or belongs to $\Kplus$. By Theorem~\ref{thm:caw}, every nonexceptional connected graph $G$ satisfies
\[
\itk{G}\le\frac{2|V(G)|}{k+2}.
\]

\begin{lemma}\label{lem:edge}
Every connected graph $G$ of order $k+2$ containing $K_k$ has a dominating edge. Consequently, $\itk{G}=2$.
\end{lemma}
\begin{proof}
Let $H$ be a $K_k$ in $G$, and write $V(G)\setminus V(H)=\{x,y\}$. Suppose first that both $x$ and $y$ have a neighbor in $H$. If they have a common neighbor $u$ in $H$, any edge of $H$ incident with $u$ dominates $G$. Otherwise choose neighbors $u$ of $x$ and $v$ of $y$ in $H$. Then $uv$ is a dominating edge.

Now suppose that $y$ has no neighbor in $H$. Since $G$ is connected, $xy\in E(G)$ and $x$ has a neighbor $u$ in $H$. Thus $ux$ is a dominating edge. In either case the ends of a dominating edge form a total $k$-clique isolating set. Since $G$ contains $K_k$, every such set has at least two vertices. Thus, the conclusion is true.
\end{proof}

\begin{lemma}\label{lem:leaf}
Let $G$ be a connected graph of order $k+2$. If $G-N_G[u]$ contains $K_k$ for some $u\in V(G)$, then $G$ is a $\Kplus$-corona of $K_1$, with $u$ as its unique vertex of degree one.
\end{lemma}
\begin{proof}
Note that $G-N_G[u]$ has order at least $k$. Thus $d_G(u)\le1$, and connectedness gives $d_G(u)=1$. Let $x$ be the neighbor of $u$. Then $G-\{u,x\}\cong K_k$, and $x$ has a neighbor in this clique. Since $G-u\in\Kplus$ and $(G-u)-x\cong K_k$, $x$ has minimum degree in $G-u$. Thus, $G$ is a $\Kplus$-corona of the vertex $u$. Moreover, $u$ is the only vertex of degree one in $G$ because $d_G(x)\geq2$ and $d_G(y)\geq k-1\geq2$ for any other vertex $y\notin\{u,x\}$.
\end{proof}

\begin{lemma}\label{lem:family}
If $G$ is a $\Kplus$-corona of $G_0$ with $|V(G_0)|=q$, then $\itk{G}=2q$.
\end{lemma}
\begin{proof}
Let $G_0$ be the base graph, with $V(G_0)=\{u_1,\ldots,u_q\}$. For each $i$, the graph $H_i\in\Kplus$ is joined to $G_0$ by the single edge $u_ix_i$, where $x_i$ has minimum degree in $H_i$. Figure~\ref{fig:corona-attachment} shows the attachment at $u_i$. Put $V_i=\{u_i\}\cup V(H_i)$ for $1\le i\le q$.

\begin{figure}[htbp]
\centering
\includegraphics[trim=2pt 2pt 2pt 2pt,width=76.89mm]{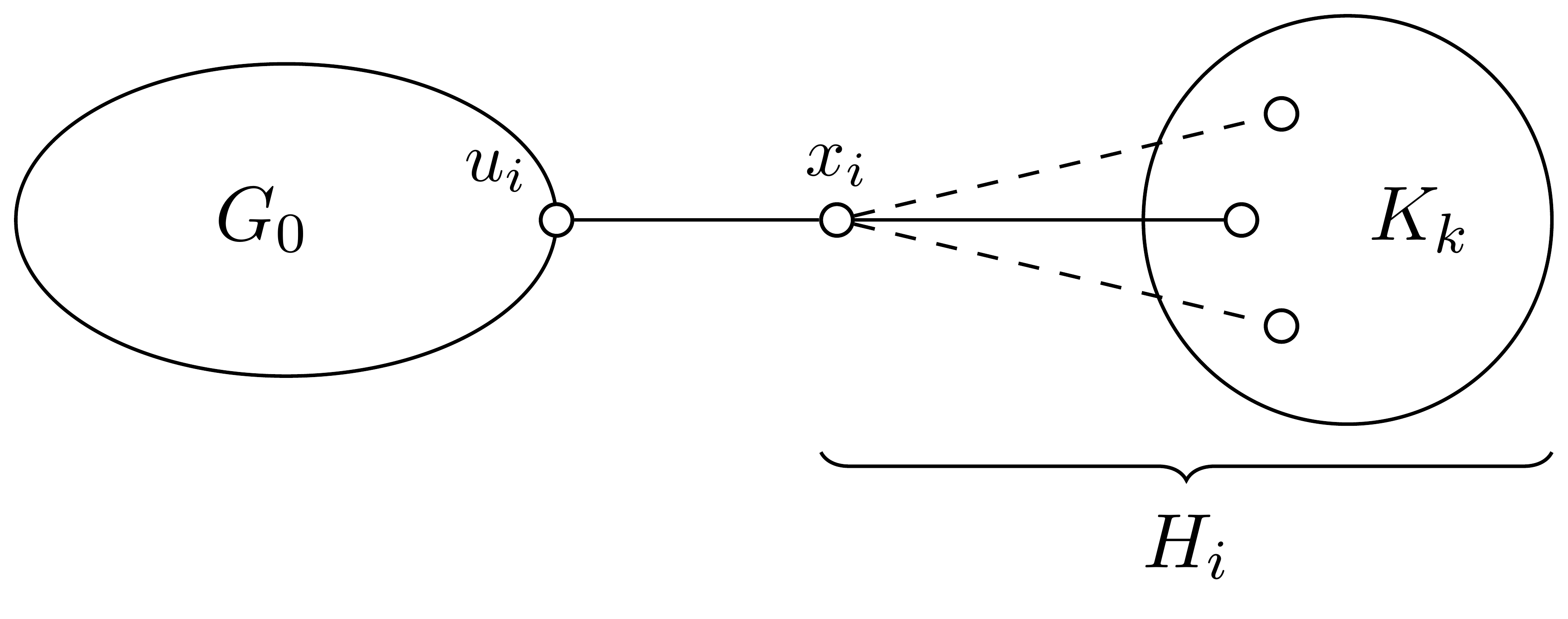}
\caption{Illustration for the attachment at $u_i$.}
\label{fig:corona-attachment}
\end{figure}

Let $D$ be a total $k$-clique isolating set of $G$. We claim that $|D\cap V_i|\ge2$ for each $i$. If $D\cap V_i=\varnothing$ or $D\cap V_i=\{u_i\}$, then $G-N[D]$ contains $H_i-x_i\cong K_k$, a contradiction. If $D\cap V_i=\{v\}$ for some $v\in V(H_i)$, then $v$ is isolated in $G[D]$ since $N_G(v)\subseteq V_i$, again a contradiction. Since the sets $V_i$ ($1\leq i\leq q$) partition $V(G)$, we have $|D|\ge2q$.

Conversely, let $D=\bigcup_{i=1}^q\{u_i,x_i\}$. Each $u_ix_i$ is an edge, so $G[D]$ has no isolated vertices. Every component of $G-N[D]$ has the form of $H_i-N[x_i]$ and has order at most $k-1$. Thus $D$ is a total $k$-clique isolating set of size $2q$, which completes the proof.
\end{proof}

\begin{lemma}\label{lem:partition}
Let $k\ge3$ and let $G$ be a connected graph satisfying $\itk{G}=\displaystyle\frac{2|V(G)|}{k+2}$. Then $V(G)$ can be partitioned into $\displaystyle\frac{|V(G)|}{k+2}$ sets, each inducing a connected graph of order $k+2$ containing a $K_k$.
\end{lemma}
\begin{proof}
By definition, we know $\itk{G}=0$ if $G$ contains no $K_k$, and $\itk{G}\geq2$ otherwise. We use induction on $\itk{G}=\displaystyle\frac{2|V(G)|}{k+2}=\ell$. Since $\ell>0$, we know $G$ contains a $K_k$ and $\ell\ge2$. If $\ell=2$, then $|V(G)|=k+2$ and $V(G)$ itself is the required part. Let $\ell\ge3$ and assume that the conclusion holds for every connected graph $G$ satisfying
\[
2\le\itk{G}=\frac{2|V(G)|}{k+2}<\ell.
\]
Now let $G$ be an arbitrary connected graph with $\itk{G}=\displaystyle\frac{2|V(G)|}{k+2}=\ell$. We aim to prove that the conclusion holds for $G$. Note that $|V(G)|>k+2$ since $\ell\ge3$.

\looseness=-1
Choose a set $S$ of $k+2$ vertices such that $G[S]$ is connected and contains a $K_k$, and such that $G-S$ has as few components as possible. Such sets exist since we can start with a $K_k$ and add two vertices, keeping the induced subgraph connected. Let $uv$ be a dominating edge of $G[S]$, given by Lemma~\ref{lem:edge}. Let $c_1$ be the number of components of $G-S$ isomorphic to $K_k$ and $c_2$ the number belonging to $\Kplus$.

\smallskip
\noindent\textbf{Claim.} If $c_2\geq1$, then every component of $G-S$ belonging to $\Kplus$ contains a vertex adjacent to $u$ or $v$.

\begin{proof}[\textit{Proof of the claim}]
\looseness=-1
Suppose that $c_2\geq1$ and some component $H$ of $G-S$ belonging to $\Kplus$ has no neighbor in $\{u,v\}$. We first show that there is a component $C$ of $G-S$ with $C\neq H$. Otherwise, $|V(G)|=|S|+|V(H)|=(k+2)+(k+1)=2k+3$, and $\ell=4-\displaystyle\frac{2}{k+2}$ would not be an integer for $k\geq3$.

Arbitrarily choose $x\in N(H)\cap S$ and $w\in N(C)\cap S$. We next show that $w=x$. Suppose that $w\ne x$, as in Figure~\ref{fig:partition-step}. Let $S':=V(H)\cup\{x\}$. Thus, $S'$ has $k+2$ vertices and induces a connected graph containing a $K_k$. Comparing the number of components of $G-S'$ with $G-S$, we know $G-S'$ has at least one fewer component than $G-S$, contrary to the choice of $S$.

\begin{figure}[!htbp]
\centering
\includegraphics[trim=2pt 2pt 2pt 2pt,width=109.51mm]{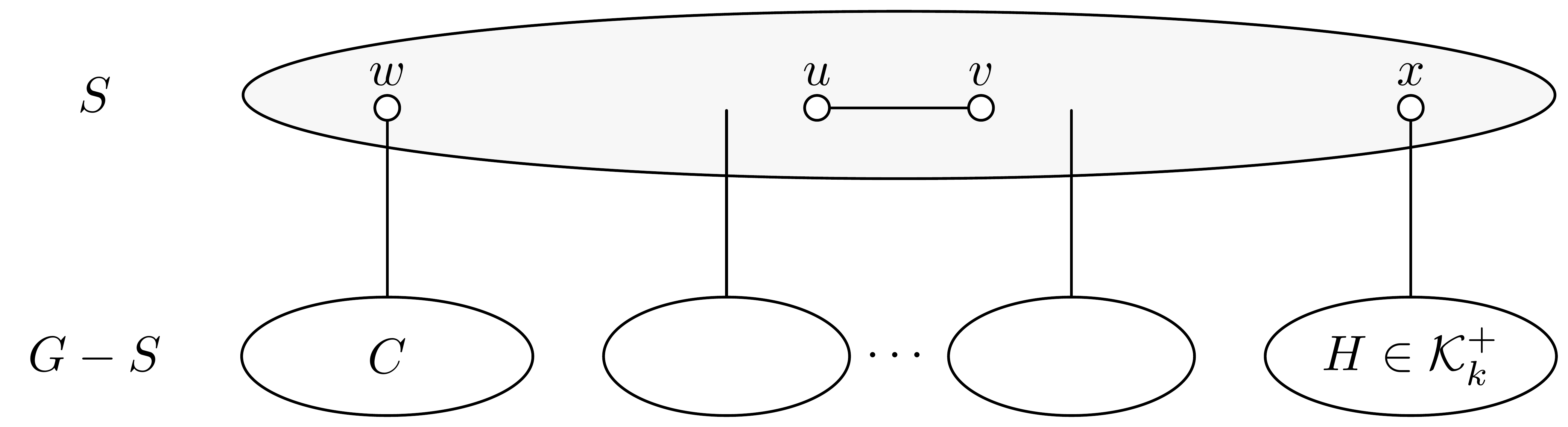}
\caption{The components $C$ and $H$ when $w\ne x$.}
\label{fig:partition-step}
\end{figure}

\looseness=-1
It follows that $x=w$ for any choice. Thus, $H$ has only one neighbor $x$ in $S$ and every other component of $G-S$ also has only this neighbor in $S$. Thus every edge between $S$ and $G-S$ meets $x$.

\setlength{\intextsep}{8pt plus 1pt minus 1pt}
\setlength{\abovecaptionskip}{6pt}
\looseness=-1
Since $uv$ dominates $G[S]$, we may assume that $x$ is adjacent to $v$. Choose $x$ and $v$. In each component belonging to $\Kplus$, choose a neighbor $z$ of $x$ in it (see Figure \ref{fig:claim-choice}). In each nonexceptional component of $G-S$, take a minimum total $k$-clique isolating set. Let $D$ be the set of all chosen vertices. Note that $G[D]$ has no isolated vertices. After deleting $N[D]$, at most $k-1$ vertices remain in $S$ and in each exceptional component of $G-S$. Moreover, each nonexceptional component contains no $k$-cliques after deleting $N[D]$. Thus, $D$ is a total $k$-clique isolating set of $G$.

\begin{figure}[!htbp]
\centering
\linespread{1}\selectfont
\includegraphics[trim=2pt 2pt 2pt 2pt,width=143.92mm]{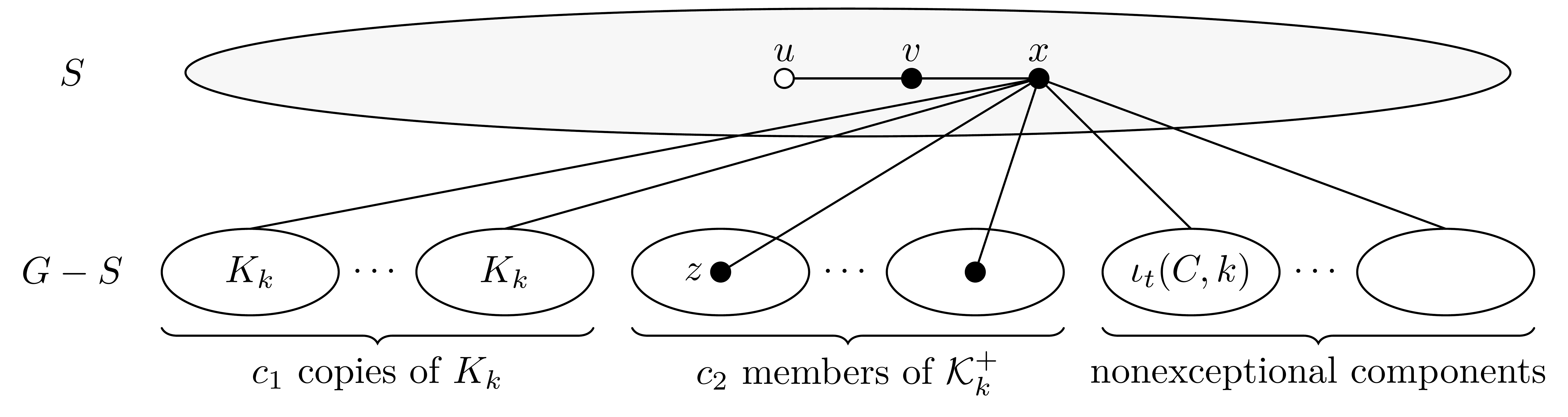}
\caption{The choice of $D$ in the claim. Filled vertices belong to $D$.}
\label{fig:claim-choice}
\end{figure}

The nonexceptional components together have $|V(G)|-(k+2)-kc_1-(k+1)c_2$ vertices. Applying Theorem~\ref{thm:caw} to each such component $C$ gives
\[
\begin{aligned}
\ell=\itk{G}\le |D|
 &\le 2+c_2+\sum_C\itk{C}\\
 &\le 2+c_2+\sum_C\frac{2}{k+2}|V(C)|\\
 &= 2+c_2+
   \frac{2}{k+2}\bigl(|V(G)|-(k+2)-kc_1-(k+1)c_2\bigr)\\
 &=\frac{2|V(G)|}{k+2}-\frac{k(2c_1+c_2)}{k+2}\\
 &<\frac{2|V(G)|}{k+2}=\ell.
\end{aligned}
\]
The last inequality is strict because $c_2\ge1$. This contradiction proves the claim.
\end{proof}

\setlength{\intextsep}{8pt plus 1pt minus 1pt}
\setlength{\abovecaptionskip}{6pt}
We now construct a set $D$. Choose $u$ and $v$. For each of the $c_2$ components belonging to $\Kplus$, the claim gives a vertex $z$ adjacent to $u$ or $v$ in it. Choose $z$, as in Figure~\ref{fig:component-choice}. For each of the $c_1$ components isomorphic to $K_k$, choose a vertex of $S$ with a neighbor in that component. Such a vertex exists, and it is adjacent to $u$ or $v$ since $uv$ dominates $G[S]$. In each nonexceptional component of $G-S$, take a minimum total $k$-clique isolating set.

\begin{figure}[!htbp]
\centering
\linespread{1}\selectfont
\includegraphics[trim=2pt 2pt 2pt 2pt,width=143.92mm]{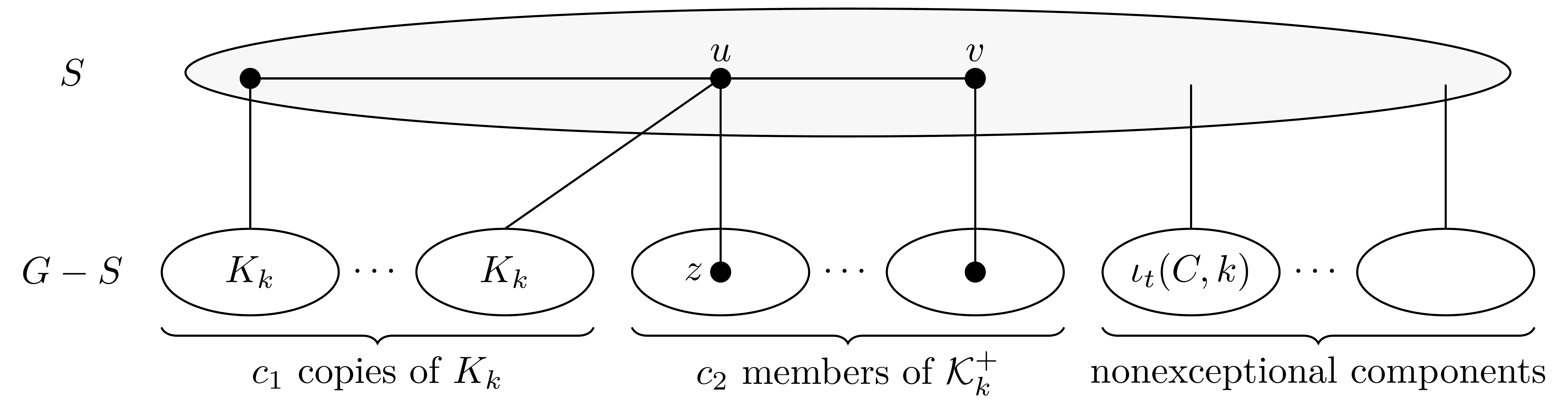}
\caption{The choice of $D$ after the claim.}
\label{fig:component-choice}
\end{figure}

\begin{samepage}
By construction, the chosen set $D$ is a total $k$-clique isolating set of $G$. Applying Theorem~\ref{thm:caw} to each nonexceptional component $C$ of $G-S$ gives
\[
\begin{aligned}
\ell=\itk{G}\le |D|
 &\le 2+c_1+c_2+\sum_C\itk{C}\\
 &\le 2+c_1+c_2+\sum_C\frac{2}{k+2}|V(C)|\\
 &\le 2+c_1+c_2+
   \frac{2}{k+2}\bigl(|V(G)|-(k+2)-kc_1-(k+1)c_2\bigr)\\
 &=\frac{2|V(G)|}{k+2}-\frac{(k-2)c_1+kc_2}{k+2}\\
 &=\ell-\frac{(k-2)c_1+kc_2}{k+2}.
\end{aligned}
\]
\end{samepage}
Since $k\ge3$, this forces $c_1=c_2=0$. Each nonexceptional component must also attain equality in Theorem~\ref{thm:caw}. Hence every component $C$ of $G-S$ satisfies $\itk{C}=\displaystyle\frac{2|V(C)|}{k+2}$.

In particular, $\itk{C}>0$, so $C$ contains a $K_k$ and $\itk{C}\ge2$. Since $|V(C)|<|V(G)|$, we have
\[
2\le \itk{C}=\frac{2|V(C)|}{k+2}<\frac{2|V(G)|}{k+2}=\ell.
\]
By the induction hypothesis, each $V(C)$ has a required partition containing $\displaystyle\frac{|V(C)|}{k+2}$ sets. The partitions of the components of $G-S$, together with $S$, give the required partition of $V(G)$.
\end{proof}

\begin{lemma}\label{lem:two}
Let $G$ be a connected graph of order $2k+4$. If $\itk{G}=4$, then $G$ is a $\Kplus$-corona of $K_2$.
\end{lemma}
\begin{proof}
Note that $\itk{G}=4=\displaystyle\frac{2|V(G)|}{k+2}$. By Lemma~\ref{lem:partition}, we can partition $V(G)$ into two sets of $k+2$ vertices, each inducing a connected graph containing a $K_k$. For an arbitrary such partition $V(G)=V_1\cup V_2$, denote its two induced subgraphs by $G_1$ and $G_2$.

For any path $P$ of order $2$ or $3$, we have
\begin{equation}
G-N[V(P)]\text{ contains a }K_k.
\tag{*}\label{eq:two-distance}
\end{equation}
Otherwise, $V(P)$ forms a total $k$-clique isolating set of $G$, contrary to $\itk{G}=4$.

We next show that every $K_k$ in $G$ lies entirely in $G_1$ or entirely in $G_2$. Suppose to the contrary that a $K_k$ meets both parts. Since $k\ge3$, this clique contains a triangle $upq$ meeting both parts. Without loss of generality, let $u\in G_1$ and $p,q\in G_2$. By Lemma~\ref{lem:edge}, $G_1$ has a dominating edge $u_1v_1$. Thus, $\{u_1,v_1,u\}$ forms a path of order two or three. Applying \eqref{eq:two-distance} to this path, we know $G_2-\{p,q\}$ contains a $K_k$. Thus, $G_2-\{p,q\}\cong K_k$. Since $G_2$ is connected, one of $p,q$, say $p$, has a neighbor $y$ in this clique. Thus, $G-N[\{u,p,y\}]$ contains a $K_k$ by \eqref{eq:two-distance}. Thus, $G_1-N_{G_1}[u]$ contains a $K_k$. By Lemma~\ref{lem:leaf}, $u$ is the unique vertex of degree one in $G_1$. Let $x$ be the neighbor of $u$ in $G_1$ (see Figure~\ref{fig:two-blocks}).

\begin{figure}[htbp]
\centering
\includegraphics[trim=2pt 2pt 2pt 2pt,width=104.22mm]{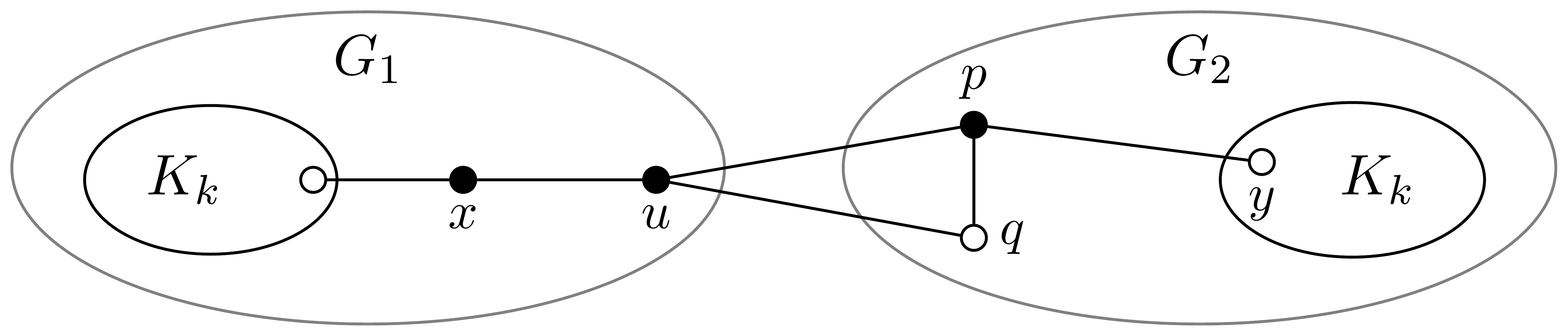}
\caption{The triangle $upq$ in a $k$-clique assumed to meet both $G_1$ and $G_2$.}
\label{fig:two-blocks}
\end{figure}

It follows that every $K_k$ meeting both parts contains $u$. Indeed, take a triangle meeting both parts in any such clique. If it has just one vertex in $G_1$, then it is the unique vertex $u$ of degree one in $G_1$ by a similar argument. If it has two vertices in $G_1$, then deleting these two vertices from $G_1$ leaves a $K_k$ by a similar argument. Since $k\ge3$ and $u$ has degree one in $G_1$, $u$ is one of the two deleted vertices. By \eqref{eq:two-distance}, $G-N[\{x,u,p\}]$ contains a $K_k$. Thus, this $k$-clique lies in $G_1$ or $G_2$ because $u$ has been deleted. Note that $G_i-N[\{x,u,p\}]$ has order at most $k-1$ for $i\in\{1,2\}$, a contradiction.

Thus, we have shown that every $K_k$ in $G$ lies entirely in $G_1$ or entirely in $G_2$. Now choose an arbitrary edge $u_1u_2$ between the two parts, with $u_1\in G_1$ and $u_2\in G_2$. Such an edge exists since $G$ is connected. Choose $z\in N_{G_1}[u_1]$ with $d_{G_1}(z)\ge2$. The set $\{z,u_1,u_2\}$ forms a path of order $2$ or $3$. By \eqref{eq:two-distance}, $G-N[\{z,u_1,u_2\}]$ contains a $K_k$. Now at most $k-1$ vertices remain in $G_1$ because $|N_{G_1}[z]|\ge3$. Every $K_k$ lies in one part, so $G_2-N_{G_2}[u_2]$ contains this clique. By Lemma~\ref{lem:leaf}, $G_2$ is a $\Kplus$-corona of $K_1$ with $u_2$ as its unique vertex of degree one. Interchanging $G_1$ and $G_2$ gives the same conclusion for $G_1$ and $u_1$.

Thus every edge between the two parts joins their unique vertices of degree one. It follows that $u_1u_2$ is the only such edge, and it is the base edge of a $\Kplus$-corona of $K_2$.
\end{proof}

\section{Main results}\label{sec:main-proof}

\begin{samepage}
\begin{mainrestated}
\mainstatement
\end{mainrestated}
\end{samepage}

\begin{proof}
If (i) holds, then $\itk{G}=2=\displaystyle\frac{2n}{k+2}$ by Lemma~\ref{lem:edge}. If (ii) holds and the base graph has $q$ vertices, then $n=q(k+2)$ and $\itk{G}=2q$ by Lemma~\ref{lem:family}.

Conversely, suppose that $\itk{G}=\displaystyle\frac{2n}{k+2}$. By Lemma~\ref{lem:partition}, $V(G)$ has a partition $V_1,\ldots,V_q$, where $q=\displaystyle\frac{n}{k+2}$ and each $G[V_i]$ is connected of order $k+2$ and contains a $K_k$. Thus $\itk{G}=2q$. If $q=1$, then (i) holds.

Suppose that $q\ge2$, and take any two parts joined by an edge, say $V_1,V_2$. By Lemma~\ref{lem:edge}, each part has a dominating edge. The ends of two such edges dominate $G[V_1\cup V_2]$, so $\itk{G[V_1\cup V_2]}\le4$. Take a minimum total $k$-clique isolating set of $G[V_1\cup V_2]$, and add the ends of a dominating edge in each remaining part. The resulting set is a total $k$-clique isolating set of $G$. Thus,
\[
2q=\itk{G}
\le \itk{G[V_1\cup V_2]}+2(q-2)
\le 4+2(q-2)=2q.
\]
Thus $\itk{G[V_1\cup V_2]}=4$. According to Lemma~\ref{lem:two}, the connected graph $G[V_1\cup V_2]$ is a $\Kplus$-corona of $K_2$. Moreover, the proof of Lemma~\ref{lem:two} shows that $V_i$ ($i\in\{1,2\}$) induces a $\Kplus$-corona of $K_1$ and the only edge between them joins their unique vertices of degree one.

Since $G$ is connected, each part has a neighboring part. They are joined by the similar way of $G[V_1]$ and $G[V_2]$. Let $u_i$ be the unique vertex of degree one in $G[V_i]$ for $1\leq i\leq q$. Hence $G_0=G[\{u_1,\ldots,u_q\}]$ is the connected base graph, and $G$ is a $\Kplus$-corona of $G_0$. This gives (ii).
\end{proof}

\section{Conclusion}\label{sec:consequences}

In this paper, we characterizes all connected graphs attaining equality in Theorem~\ref{thm:caw}, which are discribed in Theorem~\ref{thm:main}.


\begin{thebibliography}{99}

\bibitem{1} J. A. Bondy, U. S. R. Murty, Graph theory, Springer, New York, 2008.

\bibitem{BFK}
P. Borg, K. Fenech and P. Kaemawichanurat,
Isolation of $k$-cliques,
\emph{Discrete Mathematics}, \textbf{343} (2020) 111879.

\bibitem{BoutrigChellali}
R. Boutrig and M. Chellali,
Total vertex-edge domination,
\emph{International Journal of Computer Mathematics},
\textbf{95} (2018) 1820--1828.

\bibitem{BG}
G. Boyer and W. Goddard,
Disjoint isolating sets and graphs with maximum isolation number,
\emph{Discrete Applied Mathematics}, \textbf{356} (2024) 110--116.

\bibitem{BGH}
G. Boyer, W. Goddard and M. A. Henning,
On total isolation in graphs,
\emph{Aequationes Mathematicae}, \textbf{99} (2025) 623--633.

\bibitem{BCV}
R. C. Brigham, J. R. Carrington and R. P. Vitray,
Connected graphs with maximum total domination number,
\emph{Journal of Combinatorial Mathematics and Combinatorial Computing},
\textbf{34} (2000) 81--95.

\bibitem{CAW}
Y. Cao, X. An and B. Wu,
Total isolation of $k$-cliques in a graph,
\emph{Discrete Mathematics}, \textbf{348} (2025) 114689.

\bibitem{CaroHansberg}
Y. Caro and A. Hansberg,
Partial domination---the isolation number of a graph,
\emph{Filomat}, \textbf{31} (2017) 3925--3944.

\bibitem{CCZhang}
S. Chen, Q. Cui and J. Zhang,
A characterization of graphs with maximum cycle isolation number,
\emph{Discrete Applied Mathematics}, \textbf{366} (2025) 161--175.

\bibitem{CCZ}
S. Chen, Q. Cui and L. Zhong,
A characterization of graphs with maximum $k$-clique isolation number,
\emph{Discrete Mathematics}, \textbf{348} (2025) 114531.

\bibitem{CCC}
Y. Chen, S. Chen and Q. Cui,
Graphs with total isolation number equal to half the order,
\emph{Applied Mathematics and Computation}, \textbf{533} (2027) 130283.

\bibitem{CDH}
E. J. Cockayne, R. M. Dawes and S. T. Hedetniemi,
Total domination in graphs,
\emph{Networks}, \textbf{10} (1980) 211--219.

\bibitem{Ore}
O. Ore,
\emph{Theory of Graphs},
American Mathematical Society Colloquium Publications, vol.~38,
American Mathematical Society, Providence, RI, 1962.

\bibitem{PX}
C. Payan and N. H. Xuong,
Domination-balanced graphs,
\emph{Journal of Graph Theory}, \textbf{6} (1982) 23--32.

\end{thebibliography}
\end{document}